\documentclass[11pt]{amsart}

\usepackage{amsmath,amssymb,amsthm}
\usepackage{tikz-cd}
\usepackage[margin=1.2in]{geometry}
\usepackage{hyperref}
\usepackage[numbers]{natbib}

\newcounter{frcase}
\newtheorem{theorem}{Theorem}
\newtheorem{lemma}[theorem]{Lemma}
\newtheorem{corollary}[theorem]{Corollary}
\newtheorem{proposition}[theorem]{Proposition}

\theoremstyle{remark}
\newtheorem{remark}[theorem]{Remark}
\newtheorem{definition}[theorem]{Definition}

\newcommand{\Supp}{\operatorname{Supp}}
\newcommand{\Frac}{\operatorname{Frac}}
\newcommand{\Spec}{\operatorname{Spec}}
\newcommand{\PP}{\mathbb{P}}

\newcommand{\cO}{\mathcal{O}}
\newcommand{\VV}{\mathcal{V}}
\newcommand{\fr}[1]{{#1}^\mathrm{fr}}

\title[Centralizers in free group algebras]{Centralizers in free group algebras:\\ the curve is always a line}
\author{Nikita A. Miasnikov}
\author{Alexei G. Myasnikov}
\date{November 27, 2026.}

\begin{document}
\begin{abstract}
Let $k$ be a field and $F$ a free group.  In \cite{M} the first author proved that the
centralizer $C$ of a non-scalar element $u\in kF$ is either $k[t,t^{-1}]$ or the
coordinate ring of the complement of a $k$-point $p$ in a proper nonsingular
curve $W$ over $k$, and asked in effect whether $W$ can fail to be a line. 
We use a L\"uroth-type result to show that it cannot: $C\cong k[t]$ whenever $u$ is not supported on a
cyclic subgroup.  
\end{abstract}

\maketitle

\section{Introduction}

Let $k$ be a field and $F$ a free group.  For $u\in kF$, its centralizer is
the $k$-subalgebra
\[
C_{kF}(u)=\{a\in kF:au=ua\}.
\]
For $u=\sum_{g\in F}a_g g$, its support is the set 
$\Supp(u)=\{g\in F:a_g\ne0\}$.

We study the structure of $C_{kF}(u)$ for non-scalar $u$.  The
group-theoretic starting point is familiar: the centralizer of a
nonidentity element of a free group is infinite cyclic.  If
$C_F(g)=\langle r\rangle$, then $C_{kF}(g)=k[r,r^{-1}]$.
For an arbitrary element of $kF$, however, the support can contain words
that do not lie in a common cyclic subgroup, so the above result
does not determine its centralizer.

The corresponding problem for free associative algebras was solved by
Bergman in 1969~\cite{B}.  He proved that the centralizer of every
non-scalar element of $k\langle X\rangle$ is $k[z]$ for some
$z\in k\langle X\rangle$.  In particular, commuting elements can be
expressed as polynomials in one common element.  This gives a strong
restriction on the commutative subalgebras of a free associative algebra.
Alternative approaches to Bergman's theorem have also been developed
using generic matrices; see Belov-Kanel, Razavinia, and Zhang~\cite{BRZ}.

For free group algebras, the first author obtained a geometric description of
centralizers in 2018~\cite{M}.  If a non-scalar element $u$ is supported on
a cyclic subgroup, its centralizer is a Laurent polynomial algebra.
Otherwise, he proved that there exist a proper nonsingular curve $W$
over $k$ and a point $p\in W(k)$ such that
\begin{equation}\label{eq:curve}
C_{kF}(u)\cong\Gamma(W\setminus\{p\}, \cO_W).
\end{equation}
Thus the centralizer is the coordinate ring of a curve with one rational
point at infinity.  This description by itself allows curves of positive genus.
However, for homogeneous elements of nonzero degree with respect to an $\mathbb{R}$-grading of $F$,
which are not monomials,
the first author proved that $C_{kF}(u) \cong k[t]$ \cite[Proposition 6.6]{M}.  

We prove that this is always the case, namely, that the curve in \cite[Theorem 6.5]{M} is $\PP^1_k$.

To get our result about free group algebras, we will first prove the following general L\"uroth-type result:
\begin{theorem}\label{thm:main}
Let $M$ be a bi-orderable monoid such that $LM$ is a $2$-fir (see Definition~\ref{def:2fir}) for every field $L$. 
Suppose $k\subsetneq C\subseteq kM$ is a commutative finitely generated normal $k$-subalgebra.  Then
\[C\cong k[t] \qquad\text{ or }\qquad  C\cong k[t,t^{-1}]\]
or equivalently, $\Spec C\cong\PP^1_k\setminus Z$ where $Z$ consists of  $1$ or $2$ $k$-rational points.
\end{theorem}
Note that by Remark~\ref{rem:integral-closure}, if $C$ is not normal, this result can always be applied to the normalization of $C$.
\begin{corollary}\label{cor:main}
Let $F$ be a free group, let $u\in kF$ be non-scalar, and let $C$ be its centralizer in $kF$.
\begin{enumerate}
\item\label{cycliccase} If $\Supp(u)$ lies in a cyclic subgroup of $F$, then $C\cong k[t,t^{-1}]$.
\item\label{generalcase} Otherwise $C\cong k[t]$.
\end{enumerate}
\end{corollary}
The field $k$ is arbitrary, and the rank of $F$ may be infinite.
\begin{proof}
Part (\ref{cycliccase}) is \cite[Corollary 6.3]{M}.  The contribution of this paper is
Part (\ref{generalcase}).  A free group $F$ meets the hypotheses of the above theorem
because it is bi-orderable and for every field $L$, the group algebra $LF$ is a fir, in particular a $2$-fir \cite[Corollary 7.11.8]{Cohn}.  
When $C$ in the theorem is the centralizer of an element in $kF$ not supported on a cyclic subgroup, by \eqref{eq:curve} $|Z| = 1$.
\end{proof}

This result gives a complete classification in the case of a free group algebra: the centralizer of a
non-scalar element is the coordinate ring of the affine line or of the
affine line with the origin removed.  In particular, every such
centralizer is a principal ideal domain.

The conclusion also describes commuting elements inside the free group
algebra.  In the noncyclic case there is an element $z\in kF$ such that
$C_{kF}(u)=k[z]$, so every element commuting with $u$ is a polynomial in
$z$.  In the cyclic case,
$C_{kF}(u)=k[r,r^{-1}]$, where $\langle r\rangle$ is the maximal cyclic
subgroup containing $\Supp(u)$.  Thus every commuting pair with at least
one non-scalar member consists either of polynomials in one element of
$kF$ or of Laurent polynomials in one group element.

For $F\ne1$, Corollary~\ref{cor:main} also classifies the maximal commutative
$k$-subalgebras of $kF$.  Indeed, if $A$ is such a subalgebra and
$u\in A\setminus k$, then $A\subseteq C_{kF}(u)$, and the latter is
commutative; maximality gives $A=C_{kF}(u)$.

Corollary~\ref{cor:main} gives a partial answer to \cite[Open Question 7.1]{M}, which asks:

\emph{Does every finitely generated subalgebra $A\neq k$ of $kF$ admit a 
$k$-algebra homomorphism $f:A\to k[t,t^{-1}]$ which is nontrivial in the sense that $f(A)\neq k$?}

Corollary~\ref{cor:main} shows that if $A$ is commutative, then such a
homomorphism exists, since $A$ lies in the centralizer of any of its non-scalar elements.

We used AI in this work.

\section{Base Change to the Function Field and the Tautological Point}
Throughout the paper, $\otimes$ denotes $\otimes_k$.

\begin{lemma}\label{lemma:comm-alg}
Let $C \subset K$ be arbitrary commutative $k$-algebras, and $R$ a module over $C$.  
Then $K\otimes R$ is naturally a $K\otimes C$-module.
An element
$c\in C$ gives two elements of $K\otimes C$, namely $c=1\otimes c$ and $\bar c=c\otimes 1\in K$. 
Let $S\subset C$ be any set.  Then 
\begin{equation}\label{ideal-generation}
\sum\limits_{c\in S}(c-\bar{c})K\otimes R = \sum\limits_{c\in k[S]}(c-\bar{c})K\otimes R 
\end{equation}
and the sequence of $K\otimes C$-linear maps is exact:
\begin{equation}\label{eq:generic-closed}
0\to \sum\limits_{c\in k[S]}(c-\bar{c})K\otimes R \to K\otimes R\to K\otimes_{k[S]}R \to 0.
\end{equation}
\end{lemma}
\begin{proof}
 For $c,c'\in C$,
\[
cc'-\bar c\,\bar c'=(c-\bar c)\,c'+(c'-\bar c')\,\bar c,
\]
and that gives \eqref{ideal-generation}.

For $f\in K$, $r\in R$ and $c\in k[S]$, write
\[
f\otimes cr-f\bar c\otimes r = (c-\bar c)(f\otimes r).
\]
Equation \eqref{eq:generic-closed} now follows by definition of the tensor product.
\end{proof}

\subsection{The tautological point}
\begin{corollary}\label{cor:criterion}
Suppose $C$ is a domain, $K=\Frac C$, $C_K = K\otimes C$, and $v\in C$. 

\[
(v-\bar{v})C_K = \sum\limits_{c\in C}(c-\bar{c})C_K \qquad \text{iff} \qquad K\otimes_{k[v]}C = K \qquad \text{iff} \qquad k(v) = K.
\]
where the middle equality is induced by the natural multiplication map. 
\end{corollary}
\begin{proof}
The first equivalence follows from Lemma~\ref{lemma:comm-alg}.  By functoriality of extending coefficients 
\[
K\otimes_{k[v]}C \cong K\otimes_{k(v)}\left(k(v)\otimes_{k[v]}C\right).\]
Since the ring $k(v)\otimes_{k[v]}C$ is localization of $C$ by the multiplicative set $k[v]\setminus \{0\}$, 
and, being a domain, $C$ is a torsion free $k[v]$-module,  
\[C \hookrightarrow k(v)\otimes_{k[v]}C.\]
As extension of the base field preserves dimensions, 
\[
K\otimes_{k[v]}C = K \qquad \text{iff} \qquad  k(v)\otimes_{k[v]}C = k(v) \qquad \text{ iff }\qquad C\subset k(v) \qquad\text{ iff }\qquad k(v) = K.
\]
\end{proof}

\begin{remark}[Geometric Picture]
Extending coefficients from $k$ to $K$ produces the scheme $\Spec(K\otimes C)$.
The generic point of $\Spec C$ lifts to a closed \emph{tautological} $K$-point $\tilde{\eta}$ on the new scheme, 
corresponding to the multiplication map $K\otimes C \to K$ ($f\otimes c \mapsto f\bar{c}$).  
By Lemma~\ref{lemma:comm-alg}, taking $R=C$ and $S=C$, the relations $c - \bar c$ for $c\in C$ 
generate the maximal ideal of $\tilde{\eta}$, while $\bar{c}$ is the value of $c$ at $\tilde{\eta}$.
\end{remark}

Thus, if the ideal of $\tilde{\eta}$ is generated by
$v-\bar v$ for some $v\in C$ transcendental over $k$,
we obtain simultaneously that $\operatorname{tr.deg}_k K=1$
and that $K$ is rational over $k$.

\section{Proof Preliminaries}\label{Preliminaries}
We fix a monoid $M$ satisfying the hypotheses of Theorem~\ref{thm:main}.

\subsection{Bi-ordering}\label{biordering}
If $<$ is a bi-ordering on $M$ and $L$ is a
field, then for nonzero $A,B\in LM$ the largest element of $\Supp(AB)$ is
the product of the largest elements of $\Supp(A)$ and $\Supp(B)$, and its
coefficient is the product of the two leading coefficients.  In particular,
$LM$ is a domain whose units are the elements $\lambda g$ with
$\lambda\in L^\times$ and $g$ an invertible element of $M$.

\subsection{The 2-fir property}
\begin{definition}\label{def:2fir}
A \emph{$2$-generator free ideal ring} or a \emph{$2$-fir} can be defined as a domain 
(i.e., a ring without zero-divisors) with the property that: 
whenever elements $x,y$ have a nonzero common right multiple, the right ideal
they generate is principal \cite[Theorem 2.3.1]{Cohn}.
\end{definition}
\begin{lemma}\label{lem:2fir}
If $p_1,\dots,p_n$ are
elements of a $2$-fir such that every pair $p_i$, $p_j$ has a
nonzero common right multiple, then $\{p_1,\dots,p_n\}$ generates a
principal right ideal.  In particular, this holds if $p_1,\dots,p_n$ commute.
\end{lemma}
\begin{proof}
For the purposes of this proof let $A$ denote the $2$-fir.  We may assume no $p_i$ is $0$.
We show by induction on $m$ that
$J_m=p_1A+\dots+p_mA$ is principal.  Suppose $J_m=q\,A$.  
Then $p_1$ is a right multiple of $q$ and hence a nonzero common right multiple of 
$p_1$ and $p_{m+1}$ is also a right multiple of $q$.  So by the $2$-fir property, the
right ideal $q\,A+p_{m+1}A=J_{m+1}$ is principal.
\end{proof}

\subsection{No algebraic elements}\label{subsec:alg-closed}
Let $v \in kM\setminus k$.  Choose $g\in\Supp(v)$ with $g\neq 1$, 
and a bi-ordering of $M$ with $g>1$ (reverse a given bi-ordering if necessary).  
Then the largest element $r$ of $\Supp(v)$ satisfies $r>1$.
Then 
\[
\max\Supp(v^n) = r^n > r^m = \max\Supp(v^m) \qquad\text{ when }\quad n > m.
\]
Let $f\in k[x]$, $f = x^n + a_{n-1} x^{n-1} + \dots + a_1x + a_0$.  
Let $v_r$ be the coefficient of $r$ in $v$.  Then the coefficient of $r^n$ in $f(v)$ is $v_r^n\neq 0$,
and it follows that $v$ is transcendental over $k$.

\subsection{Gauss's lemma}
Let $\nu$ be a valuation on a field $K\supset k$ that vanishes on $k^\times$.  
For $A=\sum_g A_g\,g\in KM$, $A\neq 0$, put
\[
\nu(A)=\min_g \nu(A_g).
\]

\begin{lemma}[Gauss]\label{lem:gauss}
For nonzero $A,B\in KM$,
$\nu(AB)=\nu(A)+\nu(B)$.
\end{lemma}

\begin{proof}
Multiplying $A$ and $B$ by suitable elements of $K^\times$, we may assume
$\nu(A)=\nu(B)=0$.  Then $A,B$ have coefficients in the local ring
$\cO_\nu$, and their images in $\kappa(\nu)M$ are nonzero.  Since
$\kappa(\nu)M$ is a domain, the image of $AB$ is nonzero, so
$\nu(AB)=0$.
\end{proof}

\section{Principality}
\subsection{Extending the ideal of $\tilde{\eta}$ to $KM$}\label{subsec:ext-J} Let 
\[k\subset C \subset kM, \qquad K=\Frac C\]
 with $C$ commutative finitely generated $k$-algebra.
Put 
\[R=kM, \qquad R_K=K\otimes R=KM.\]
 
 The field $K$ is central in $R_K$.  

An observation key to the proof of Theorem~\ref{thm:main} is the following: 
$R$ is a left $C$-module, so \(R_K\) is a \(K\otimes C\)-module.  
For any \(p_1,\dots, p_n \in K\otimes C\), the sum
\[\sum_{i=1}^n p_i R_K\]
is both a right ideal of \(R_K\) and a left \(K\otimes C\)-submodule. 
This bimodule structure is the bridge by which the non-commutative $2$-fir property of \(R_K\) 
controls commutative geometry of \(\Spec(K\otimes C)\).

Let
\[
J=\sum_{c\in C}(c-\bar c)\,R_K ,
\]
a right ideal of $R_K$.

\begin{remark}\label{lem:proper}
Let $S\subset C$ be a set.
Since $K$ is flat over $k[S]$ and $C\subseteq R$,
the map 
\[
K\otimes_{k[S]} C\hookrightarrow K\otimes_{k[S]} R
\]
 is injective. 
In particular, setting $S=C$ gives $K\otimes_C R\neq 0$, hence $J$ is proper.
\end{remark}
\begin{lemma}\label{lem:principal}
$J=D\,R_K$ for some $D\in R_K$, and $D$ is not a unit.
\end{lemma}

\begin{proof}
Let $c_1,\dots,c_r$ generate $C$ as a $k$-algebra.
Then by \eqref{ideal-generation}, $J$ is generated as a right ideal by $p_i=c_i-\bar c_i$,
$i=1,\dots,r$.  The $p_i$ commute pairwise, hence by Lemma~\ref{lem:2fir}, $J$ is principal.  Finally, $D$ is not a
unit by Remark~\ref{lem:proper}.
\end{proof}

\subsection{Proposition $k(v)=K$}
For ease of speech, will formally think of valuations as associated to points without making any 
implications about the nature of those points.
\begin{proposition}\label{prop:principality}  Under the notation and assumptions of Subsection~\ref{subsec:ext-J}, 
suppose there is a set $\VV$ of discrete valuations on $K/k$ and $\nu_p\in \VV$ is such that, denoting for brevity 
\[E= \cap_{\nu\in\VV\setminus\{\nu_p\}}\cO_\nu\] and $\cO_p$ the local ring of $\nu_p$,
\[k = \cO_p \cap E \subsetneq E \subseteq C.\]
Then for $v\in E$ with a pole at $p$ of lowest positive order, 
\[J = (v - \bar{v})R_K\qquad \text{and}\qquad k(v) = K.\]
\end{proposition}
\begin{proof}

Set $s = -\nu_p(v)$.  Thus $s$ is the order of the pole of $v$ at $p$. 

Since $v-\bar v\in J$,
Lemma~\ref{lem:principal} gives
\begin{equation}\label{eq:fact}
v-\bar v=D\,q\qquad\text{for some } q\in R_K .
\end{equation}

\subsection*{Step 1: contents of $v-\bar v$}
Write $v=\sum_g a_g\,g$ with $a_g\in k$.  The coefficient of $g\neq 1$ in
$v-\bar v$ is $a_g$, and the coefficient of $1$ is $a_1-\bar v$.  As $v$ is
not a scalar, some $a_g$ with $g\neq 1$ is nonzero.  Since $\bar v$ is
regular away from $p$ and has a pole of order $s$ at $p$,
\begin{equation}\label{eq:content}
\nu_P(v-\bar v)=0\ \ (P\neq p),\qquad \nu_p(v-\bar v)=-s .
\end{equation}

\subsection*{Step 2: normalizing by an extreme coefficient}
Choose $g\in\Supp(v)$ with $g\neq 1$, and a bi-ordering of $M$ with $g>1$
(reverse a given bi-ordering if necessary).  Then the largest element $g_1$
of $\Supp(v-\bar v)$ satisfies $g_1>1$, so its coefficient is
$a_{g_1}\in k^\times$.  Let $D_{\max}$ and $q_{\max}$ denote the coefficients of
the largest elements of $\Supp(D)$ and $\Supp(q)$.  By Subsection~\ref{biordering} and
\eqref{eq:fact},
\[
D_{\max}\,q_{\max}=a_{g_1}\in k^\times.
\]
Replacing $(D,q)$ by $(D f^{-1}, fq)$ with $f=D_{\max}\in K^\times$,
which changes neither \eqref{eq:fact} nor $J=D\,R_K$, we may assume
\[
D_{\max}=1,\qquad q_{\max}=a_{g_1}\in k^\times.
\]

\subsection*{Step 3: the coefficients of $D$ and $q$}
Because $D$ and $q$ each have a coefficient in $k^\times$, we have
$\nu_P(D)\le 0$ and $\nu_P(q)\le 0$ for every $P$.  By
Lemma~\ref{lem:gauss} and \eqref{eq:content}, for $P\neq p$,
\[
\nu_P(D)+\nu_P(q)=0,\qquad\text{hence}\qquad \nu_P(D)=\nu_P(q)=0 ,
\]
and at $p$,
\[
\nu_p(D)=-a,\qquad \nu_p(q)=-(s-a)\qquad\text{for } 0\le a \le s.
\]
So every coefficient of $D$ is regular away from $p$ with a pole of order
at most $a$ at $p$, and similarly for $q$ with $s-a$. 
Since $s$ is the lowest possible positive pole order at $p$ for functions regular away from $p$, either
\[
a=0 \text{ and } D\in kM\qquad\text{ or }\qquad a=s \text{ and } q \in kM.
\]

\subsection*{Step 4: one of the factors is a unit}
For a $k$-linear map $\phi\colon K\to k$, let $\Phi=\phi\otimes\mathrm{id}\colon KM\to kM$ be
$\phi$ applied to coefficients.  Then 
\[
\Phi(xA)=x\,\Phi(A),\qquad \Phi(Ax)=\Phi(A)\,x \qquad \text{ for } x\in kM, A\in KM.
\]
Since $v\notin k$, the elements $1$ and $\bar v$ of $K$ are linearly independent over $k$.  
Fix $\phi$ with $\phi(1)=0$ and $\phi(\bar v)=-1$.  Then
\[
\Phi(v-\bar v)=\phi(1)\,v-\phi(\bar v)=1.
\]

\emph{Case $a=0$.}  Then $D\in kM$ and applying $\Phi$ to \eqref{eq:fact} gives $D\,\Phi(q)=1$, so $D$ is a unit
of $kM$, contradicting Lemma~\ref{lem:principal}.

\emph{Case $a=s$.}  Now $q\in kM$, and applying $\Phi$
to \eqref{eq:fact} gives $\Phi(D)\,q=1$.  So $q$ is a unit, and
\begin{equation}\label{eq:J}
J=D\,R_K=(v-\bar v)\,R_K .
\end{equation}

\subsection*{Step 5: $k(v)=K$}
In the commutative diagram of $K\otimes C$-linear maps
\[
\begin{tikzcd}[column sep=large, row sep=large]
K\otimes_{k[v]} C \arrow[r] \arrow[d] & K\otimes_{k[v]} R \arrow[d] \\
K\cong K\otimes_C C \arrow[r] & K\otimes_C R
\end{tikzcd}
\]
the horizontal arrows are injective by flatness of $K$ (Remark~\ref{lem:proper}), while the vertical arrow on the right is an isomorphism
by Lemma~\ref{lemma:comm-alg} and \eqref{eq:J}  and the left vertical arrow is surjective by definition of the tensor product 
(see \eqref{eq:generic-closed}).  This makes the left vertical arrow also injective, hence an isomorphism.  
Then by Corollary~\ref{cor:criterion}, 
\[k(v) = K.\]

\end{proof}
\section{Proof of Theorem \ref{thm:main}}
\subsection*{Step 6: $\operatorname{tr.deg}_k K = 1$}
If an element $r\in K$ is algebraic over $k$, then it is integral over $C$, and hence is in $C$ by the normality assumption.  
But then since $C\subset kM$, Subsection~\ref{subsec:alg-closed} implies that $r\in k$.  
Thus $k$ is algebraically closed in $K$ and since $C\ne k$, $\operatorname{tr.deg}_k K \ge 1$.

For any set $S\subset K$, a maximal algebraically independent subset of $S$ is a transcendence basis of $k(S)$. Thus, taking $S=C$, 
if $\operatorname{tr.deg}_k K \ge 2$, there are 2 algebraically independent elements $x, y\in C$. 

Apply Proposition~\ref{prop:principality} to $A=k[x,y]$ with fraction field $k(x,y)$, taking the prime-divisor
valuations of $\PP^2_k$ and distinguishing the line at infinity.
By unique factorization in $A$, we have $E=A$.  Since $\nu_\infty(f)=-\deg f$ for every nonzero $f\in A$, where $\deg f$ is the total
degree of $f$ as a polynomial in $x, y$,
we have $E\cap\cO_\infty=k$, and $x$ has minimal positive pole order $1$.
The proposition therefore gives $k(x,y)=k(x)$, a contradiction.
Hence $\operatorname{tr.deg}_k K = 1$.

\subsection*{Step 7: $K = k(v)$}

Let $W$ be a normal proper curve over $k$ containing $\Spec C$ as an open subscheme.
Then $C$ with all places of $K/k$ as $\VV$ and any place in $W\setminus \Spec C$ as $p$ satisfy the hypothesis of 
Proposition~\ref{prop:principality}. Indeed,
\[
E=\Gamma(W\setminus\{p\},\cO_W)\subseteq C,\qquad E\cap\cO_{W,p}=\Gamma(W,\cO_W)=k,
\]
where the last equality is by properness and Subsection~\ref{subsec:alg-closed}.  Also, since $W\setminus\{p\}$ is
affine, $k\subsetneq E$.
Applying the proposition, $K=k(v)$,
so $v$ induces an isomorphism $W\cong\PP^1_k$ taking $p$ to $\infty$.
In particular, $p$ is $k$-rational. Since $p$ was arbitrary, every point
at infinity is $k$-rational.

\subsection*{Step 8: At most $2$ points at $\infty$}
Identify $W$ with $\PP^1_k$ via $v$, and let $a_1$
be the coefficient of $1$ in $v$.
If $a\in k$ is another deleted point, then $v-a$
is a non-scalar unit of $C$, hence of $kM$.
By Subsection~\ref{biordering}, its coefficient
of $1$ must vanish. Thus $a=a_1$.
Consequently there are at most two points at infinity.
\qed

\section{Complements}
\begin{remark}
One can weaken the hypothesis of Lemma~\ref{lem:2fir} to require that the graph
with vertices $p_1,\dots,p_n$, having an edge between $p_i$ and
$p_j$ if and only if $p_i$ and $p_j$ have a nonzero common right
multiple, is connected. 
\end{remark}
\begin{remark}[Integral closure]\label{rem:integral-closure}
Suppose $k\subsetneq E \subset kM$ is a finitely generated commutative $k$-algebra.
Let $\overline{E}$ be the integral closure of $E$ in $\Frac E$.   
By \cite[Corollary 4.4]{B}, the inclusion of $E$ in $kM$ extends uniquely to an embedding of $\overline{E}$ 
in $kM$.  Let $C$ be the image ring under this embedding.  By the finiteness of integral closure,  
$C$ satisfies the hypotheses of Theorem~\ref{thm:main}.
\end{remark}
\begin{remark}[An irreducibility statement]
Steps 1--4 use only the factorization \eqref{eq:fact}, not the origin of
$D$.  They show that for $v$ regular away from $p$ and of minimal positive pole at $p$, $v-\bar v$
is an atom of $KM$.
\end{remark}
\begin{remark} 
Free groups and, more generally, locally free groups furnish examples with both $1$ and $2$ points at infinity.  
We wonder if any other groups satisfy the hypotheses of Theorem~\ref{thm:main}.
\end{remark}
\begin{remark} If the finite generation assumption were dropped from Theorem~\ref{thm:main}, 
the theorem would become false.  A counter-example is 
\[
M = t^\mathbb{Q},\qquad C=kM=\bigcup_{n\ge1}k[t^{\pm1/n!}],
\]
a nested union.  Every finite generating set lies in one stage.
\end{remark}

\begin{remark} 
In a mind-blowing \citeyear{derksen2025invariantsfinitegroupsacting} paper,
\citeauthor{derksen2025invariantsfinitegroupsacting}
give \cite[Corollary~5.3]{derksen2025invariantsfinitegroupsacting}
an explicit parametrization of arbitrary elliptic curves $s^2=f(r)$,
$\operatorname{char}k\ne 2$, by elements of the universal localization ring
\[k\langle x, y, (xy-yx)^{-1}\rangle.\]
\end{remark}

\section{Fractional Closure}
\begin{definition}
Let $A$ be a commutative subalgebra of a domain $R$.
The \emph{fractional closure} of $A$ in $R$ is
\[
\fr{A}=\{y\in R: ay=b
\text{ for some } a,b\in A,\ a\neq 0\}.
\]
\end{definition}

We leave it to the reader to verify that $\fr{A}$
is a commutative subalgebra of $R$, canonically embedded
in $\Frac A$ over $A$, and that taking fractional closure
is idempotent (cf. \cite[Proposition 4.3]{B}).

Let $E$ and $C$ be as in Remark~\ref{rem:integral-closure}.
Since $E\subseteq C\subseteq \fr{E}$, we have
$\fr{E}=\fr{C}$.  
Hence we state our corollary in terms of $C$ alone:
\begin{corollary}\label{cor:fractional-closure}
Let $C$ be as in Remark~\ref{rem:integral-closure}.
There are 3 cases:
\begin{center}
\renewcommand{\arraystretch}{1.3}
\begin{tabular}{clll}
\hline
Case & $C$ & Condition on $v$ & $\fr{C}$\\
\hline
\refstepcounter{frcase}\thefrcase\label{item:poly}
  & $k[v]$ & $v\notin k+(kM)^\times$ & $k[v]$\\
\refstepcounter{frcase}\thefrcase\label{item:deleted-point}
  & $k[v]$ & $v\in M^\times\setminus\{1\}$ & $k[v,v^{-1}]$\\
\refstepcounter{frcase}\thefrcase\label{item:missing-point}
  & $k[v,v^{-1}]$ &  $v\in M^\times\setminus\{1\}$ & $k[v,v^{-1}]$\\
\hline
\end{tabular}
\end{center}
In particular, $\fr{E}$ is finitely generated
and integrally closed.
\end{corollary}

\begin{proof}
By Theorem~\ref{thm:main}, $C=k[v]$ or $C=k[v,v^{-1}]$. In the Laurent case $v$
is a unit of $kM$ hence $v=\mu g$ for $g\in M^\times\setminus\{1\}$ and $\mu\in k^\times$. In the  polynomial case, if $v\in k+(kM)^\times$, then $v=\beta + \mu g$ with $\beta\in k$ and $\mu, g$
as before.  In either case, $v\mapsto g$ induces an automorphism of the $k$-algebra $C$ which
allows us replace $v$ with $g$. Finally $v\neq1$ because $k\subsetneq C$.

Case~\ref{item:missing-point} immediately follows from case~\ref{item:deleted-point} 
by idempotence, so it remains to show cases~\ref{item:poly} and~\ref{item:deleted-point}.
We will treat these at the same time.  It is obvious in both cases that $\fr{C}$ is at least as large as is claimed.
Therefore our job will be done if we choose an arbitrary element of $\fr{C}$ 
and show that it resides in the ring claimed for each case.

Let $y\in \fr{k[v]}$, so that $ay=b$ for some
relatively prime $a,b\in k[v]$, $a\neq 0$.
Writing $ra+sb=1$ with $r,s\in k[v]$, we obtain
\[
a(r+sy)=1.
\]
Thus $a$ is a unit of $kM$.

If $\deg_v a=0$, then $a\in k^\times$ and $y=a^{-1}b\in k[v]$.

Suppose $\deg_v a=n>0$, and let us work over an algebraic closure $\overline{k}$ of $k$. 

For every root $\alpha$ of $a$, regarded as a polynomial in $v$, 
the element $v-\alpha$ divides $a$ in the commutative ring
$\overline{k}[v]$, hence is a unit of $\overline{k}M$.
Then 
\[
v\in \left(\overline{k} + \left(\overline{k}M\right)^\times\right)\bigcap kM = k + (kM)^\times,
\]
eliminating case~\ref{item:poly}. 
Hence we are in case~\ref{item:deleted-point} where $v\in M^\times\setminus\{1\}$.
But by Subsection~\ref{biordering}, units of $\overline{k}M$ are supported on singletons, so $v-\alpha$
being a unit implies $\alpha=0$. Then $a=\lambda v^n$ with $\lambda\in k^\times$ and $y=a^{-1}b\in k[v,v^{-1}].$
\end{proof}

\bibliographystyle{plainnat}
\bibliography{luroth3}
\end{document}